\documentclass[11pt,letterpaper]{amsart}
\usepackage[letterpaper,hmargin=1in,vmargin=1in]{geometry}
\usepackage{amsmath,amssymb,amsthm}
\usepackage[colorlinks=true,linkcolor=blue,citecolor=blue,urlcolor=blue]{hyperref}
\hypersetup{pdftitle={The Lambda(4) constant of the squares},pdfauthor={Mark Lewko}}
\numberwithin{equation}{section}
\theoremstyle{plain}
\newtheorem{theorem}{Theorem}[section]
\newtheorem{proposition}[theorem]{Proposition}
\newtheorem{lemma}[theorem]{Lemma}

\newcommand{\T}{\mathbb T}
\newcommand{\R}{\mathbb R}
\newcommand{\Z}{\mathbb Z}
\newcommand{\C}{\mathbb C}
\newcommand{\ind}{\mathbf 1}
\newcommand{\dt}{\,dt}
\newcommand{\dx}{\,dx}
\newcommand{\leg}[2]{\left(\frac{#1}{#2}\right)}
\newcommand{\wh}{\widehat}
\newcommand{\Ip}{\mathcal I_p}
\begin{document}

\title{The \texorpdfstring{\(\Lambda(4)\)}{Lambda(4)} constant of the squares}
\author{Mark Lewko}
\address{Lebanon, New Hampshire, USA}
\email{mlewko@gmail.com}

\begin{abstract}
Let \(K_4(N)\) denote the \(\Lambda(4)\) constant of the first \(N\) squares,
that is, the best constant in the inequality
\(\|\sum_{n\leq N}a_ne(n^2t)\|_{L^4(\T)}\leq K_4(N)(\sum_{n\leq N}|a_n|^2)^{1/2}\).
We prove that \(K_4(N)\lesssim(\log N)^{1/2}\). This confirms a conjecture
of Bourgain, who asked for a bound by a power of \(\log N\). The proof
uses only classical tools from Fourier analysis and number theory. The
key ingredient is a pointwise inequality which bounds a
trigonometric polynomial \(F\) with frequencies in the squares by
\(2\sqrt p\) times the average of \(|F|\) over the translates by multiples
of \(1/p\), for every odd prime \(p\). Assuming the generalized Riemann
hypothesis, we obtain the sharp estimate
\(K_4(N)\lesssim(\log N)^{1/4}\).
\end{abstract}
\maketitle

\section{Introduction}

Let \(\T=\R/\Z\) be endowed with normalized Lebesgue measure and let
\(e(t)=e^{2\pi it}\). For \(N\geq 2\) and \(2<p\leq 4\), let \(K_p(N)\)
denote the best constant in the inequality
\begin{equation}\label{original}
 \left\|\sum_{n=1}^N a_n e(n^2t)\right\|_{L^p(\T)}
 \leq K_p(N)\left(\sum_{n=1}^N|a_n|^2\right)^{1/2}
\end{equation}
where the \(a_n\) are arbitrary complex numbers. A well-known problem of
Rudin~\cite[Section 4.6]{R} asks if the squares form a \(\Lambda(p)\) set
for each \(2<p<4\). That is, for each such \(p\), is \(K_p(N)\) bounded
independently of \(N\)?

Here we consider the endpoint \(p=4\). It is well known that the squares
are not a \(\Lambda(4)\) set. Indeed, taking \(a_n=1\) for each \(n\),
one has
$$
 \int_\T\left|\sum_{n=1}^N e(n^2t)\right|^4\dt\asymp N^2\log N ,
$$
see for instance~\cite[(1.7)]{B}. Consequently
\(K_4(N)\gtrsim(\log N)^{1/4}\). For completeness we include a proof of
this lower bound in Section~\ref{sharpness}. In the other direction,
expanding the fourth moment
and using the divisor bound for the number of representations of an
integer as a sum of two squares gives \(K_4(N)\lesssim_\epsilon N^\epsilon\).
Bourgain~\cite{B} conjectured that \(K_4(N)\lesssim(\log N)^C\) for some
absolute constant \(C\). We refer the reader to Cilleruelo and
Granville~\cite[Section 6]{CG} and Gabdullin~\cite[Conjecture 1.2]{G} for
further discussion of this problem. Our first result confirms Bourgain's
conjecture.

\begin{theorem}\label{elemthm}
For \(N\geq 2\) we have \(K_4(N)\lesssim(\log N)^{1/2}\).
\end{theorem}

The proof of Theorem~\ref{elemthm} uses only classical tools, namely
Parseval's identity, Gauss sums and Chebyshev's estimates for primes.
Let \(F\) denote the
trigonometric polynomial on the left of \eqref{original}. The key
ingredient is the inequality
$$
 |F(t)|\leq\frac{2}{\sqrt p}\sum_{a=0}^{p-1}|F(t+a/p)|
$$
which holds for every odd prime \(p\) and every \(t\in\T\). Thus if
\(|F(t)|\) is large, then for each odd prime \(p\) which is small compared
to \(|F(t)|^2\), the average of \(|F|\) over the points
\(t,t+1/p,\ldots,t+(p-1)/p\) is large as well. We then estimate the
measure of the set on which many of these averages are simultaneously
large.

Assuming the generalized Riemann hypothesis (GRH) for Dirichlet
\(L\)-functions, we obtain the optimal power of the logarithm using the
explicit formula. We refer the reader to~\cite{GRH,check} for the
recently announced proof of GRH and its formal verification.

\begin{theorem}\label{main}
Assume GRH. Then
\begin{equation}\label{sharp}
 \int_\T\left|\sum_{n=1}^N a_n e(n^2t)\right|^4\dt
 \lesssim \log N\left(\sum_{n=1}^N|a_n|^2\right)^2 .
\end{equation}
In particular \(K_4(N)\asymp(\log N)^{1/4}\).
\end{theorem}

After some background in Section~\ref{background}, we prove
Theorem~\ref{elemthm} in Section~\ref{elementary}. The proof of
Theorem~\ref{main} occupies Sections~\ref{reduction} through~\ref{nt}.
In Section~\ref{reduction} we use duality to reduce \eqref{sharp} to a
restriction estimate for the squares. In Section~\ref{characters} we
deduce this estimate from an inequality which majorizes the indicator
function of the squares by a constant and a sum of Legendre symbols over
primes. This inequality is proved in Section~\ref{nt}, and it is here
that we use GRH. In Section~\ref{sharpness} we give a proof of the lower
bound for \(K_4(N)\) and make some further remarks.

Throughout, \(A\lesssim B\) denotes \(A\leq CB\) for an absolute constant
\(C\), and \(A\asymp B\) denotes \(A\lesssim B\) and \(B\lesssim A\). A
subscript indicates that the constant is allowed to depend on the given
parameter. With the exception of the exponent in \(K_p(N)\), the letter
\(p\) always denotes a prime. We say that a positive number is dyadic if
it is an integer power of two.

\section{Background and notation}\label{background}

We write \(\wh h(m)=\int_\T h(t)e(-mt)\dt\) for the Fourier coefficients
of a function \(h\) on \(\T\). If \(h\) is a trigonometric polynomial of
degree at most \(D\), then
$$
 h(t)=\sum_{|m|\leq D}\wh h(m)e(mt).
$$
In this context Parseval's identity states that
$$
 \int_\T |h(t)|^2\dt=\sum_{|m|\leq D}|\wh h(m)|^2.
$$

For a prime \(p\) put
$$
 A_ph(t)=\frac1p\sum_{a=0}^{p-1} h(t+a/p).
$$
The average of \(e(ma/p)\) over \(0\leq a<p\) is one if \(p\mid m\) and
zero otherwise. Indeed, if \(p\mid m\) then every term is equal to one.
Otherwise \(z=e(m/p)\) satisfies \(z\ne1\) and \(z^p=1\), so that
\(1+z+\cdots+z^{p-1}=(1-z^p)/(1-z)=0\). Now the term \(\wh h(m)e(mt)\) in
the Fourier expansion of \(h\) is multiplied by \(e(ma/p)\) when \(t\) is
replaced by \(t+a/p\). Thus averaging in this manner picks out the terms
for which \(m\) is a multiple of \(p\). That is, for every trigonometric
polynomial \(h\) we have
\begin{equation}\label{projection}
 A_ph(t)=\sum_{\substack{m\in\Z\\p\mid m}}\wh h(m)e(mt).
\end{equation}

Let \(\chi_p(m)\) denote the Legendre symbol. This is \(0\) if \(p\mid m\),
\(1\) if \(m\) is a nonzero square modulo \(p\), and \(-1\) otherwise.
Multiplying the Fourier coefficients of \(h\) by \(\chi_p\) can also be
expressed in terms of the translates of \(h\) by multiples of \(1/p\).

\begin{lemma}\label{gausslemma}
Let \(p\) be an odd prime. There are complex numbers \(c_1,\ldots,c_{p-1}\)
with \(|c_a|=p^{-1/2}\) such that for every trigonometric polynomial \(h\)
we have
\begin{equation}\label{translate}
 \sum_m\chi_p(m)\wh h(m)e(mt)
       =\sum_{a=1}^{p-1}c_a h(t+a/p).
\end{equation}
\end{lemma}
\begin{proof}
There are \(1+\chi_p(m)\) solutions to \(r^2\equiv m\pmod p\), since \(0\)
has one square root and a nonzero square has two. For each \(r\), the
average of \(e(a(m-r^2)/p)\) over \(a\) equals one if
\(r^2\equiv m\pmod p\) and zero otherwise. Thus
$$
 1+\chi_p(m)
 =\sum_{r=0}^{p-1}\frac1p\sum_{a=0}^{p-1}e\big(a(m-r^2)/p\big)
 =1+\sum_{a=1}^{p-1}c_a e(am/p),\qquad
 c_a=\frac1p\sum_{r=0}^{p-1}e(-ar^2/p).
$$
Here the \(1\) on the right is the contribution from \(a=0\). It follows
that \(\chi_p(m)=\sum_{a=1}^{p-1}c_a e(am/p)\).

We next compute \(|c_a|\) for \(1\leq a<p\). Expanding
\(|c_a|^2=c_a\overline{c_a}\) as a double sum over \(r\) and \(s\), the
phase which occurs is \(-a(r^2-s^2)/p\). The change of variables
\(u=r-s\), \(v=r+s\) is invertible modulo \(p\), since \(p\) is odd, and
\(r^2-s^2=uv\). Thus
$$
 p^2|c_a|^2=\sum_{r,s\bmod p} e\big(-a(r^2-s^2)/p\big)
   =\sum_{u\bmod p}\,\sum_{v\bmod p} e(-auv/p)=p.
$$
In the last equality the inner sum vanishes unless \(u=0\), in which case
it equals \(p\). We have shown that \(|c_a|=p^{-1/2}\).

Finally, we multiply the identity
\(\chi_p(m)=\sum_{a=1}^{p-1}c_a e(am/p)\) by \(\wh h(m)e(mt)\) and sum in
\(m\). The factor \(e(am/p)\) changes \(e(mt)\) to \(e(m(t+a/p))\), and
the sum of \(\wh h(m)e(m(t+a/p))\) over \(m\) is \(h(t+a/p)\). This gives
\eqref{translate}.
\end{proof}

The absolute value of a trigonometric polynomial need not be a
trigonometric polynomial. We will use the following standard observation
to deal with this issue.

\begin{lemma}\label{majorantlemma}
For each positive integer \(D\) there are trigonometric polynomials
\(V,W\) of degree less than \(2D\) with
$$
 \wh V(m)=1\quad (|m|\leq D),\qquad |V(t)|\leq W(t),\qquad
 \int_\T W(t)\dt=3.
$$
In particular, if \(F\) is a trigonometric polynomial of degree at most
\(D\), there is a trigonometric polynomial \(h\) of degree less than
\(2D\) such that \(|F|\leq h\) and \(\|h\|_2\leq 3\|F\|_2\).
\end{lemma}
\begin{proof}
Let \(\Phi_D\) be the Fej\'er kernel
$$
 \Phi_D(t)=\frac1D\left|\sum_{r=0}^{D-1}e(rt)\right|^2
          =\sum_{|m|<D}\left(1-\frac{|m|}{D}\right)e(mt).
$$
The last identity follows on expanding the square and counting the pairs
\(r,s\) with \(r-s=m\). In particular \(\Phi_D\geq0\), \(\int_\T\Phi_D=1\)
and \(\Phi_D\) has degree less than \(D\). Put
\begin{equation}\label{cutoff}
 V=2\Phi_{2D}-\Phi_D,\qquad W=2\Phi_{2D}+\Phi_D .
\end{equation}
For \(|m|\leq D\) we have
\(\wh V(m)=2(1-|m|/(2D))-(1-|m|/D)=1\). Since the Fej\'er kernels are
nonnegative we have \(|V|\leq W\), and their normalization gives
\(\int_\T W=2+1=3\). Both \(V\) and \(W\) have degree less than \(2D\).

Now let \(F\) have degree at most \(D\). Convolution with \(V\)
multiplies the Fourier coefficient at \(m\) by \(\wh V(m)\), which is one
for each of the frequencies of \(F\). Thus \(V*F=F\), and since
\(|V|\leq W\) we have
$$
 |F(t)|=\left|\int_\T V(s)F(t-s)\,ds\right|
 \leq\int_\T W(s)|F(t-s)|\,ds .
$$
We take \(h=W*|F|\), which is the function on the right. Expanding \(W\)
in the convolution gives
$$
 h(t)=\int_\T W(t-s)|F(s)|\,ds
     =\sum_{|m|<2D}\wh W(m)\wh{|F|}(m)e(mt).
$$
Thus \(h\) is a trigonometric polynomial of degree less than \(2D\), even
though \(|F|\) need not be. By Minkowski's inequality and the translation
invariance of the \(L^2\) norm we have
$$
 \|h\|_2\leq\int_\T W(s)\|F(\cdot-s)\|_2\,ds=3\|F\|_2 ,
$$
which completes the proof.
\end{proof}

Finally, we recall two standard estimates for primes. Write
\(\vartheta(X)=\sum_{p\leq X}\log p\). Then
\begin{equation}\label{cheb}
 \vartheta(X)\lesssim X,\qquad
 \sum_{P/4<p\leq P}\log p\gtrsim P
\end{equation}
for \(X\geq 1\) and \(P\geq 4\). Both estimates go back to Chebyshev,
see for instance~\cite[Chapter XXII]{HW}. The second also follows at once
from the prime number theorem, which gives
\(\vartheta(P)-\vartheta(P/4)\sim 3P/4\).

\section{Proof of Theorem~\ref{elemthm}}\label{elementary}

Let \(F(t)=\sum_{n=1}^N a_ne(n^2t)\). Since a prime divides \(n^2\) if
and only if it divides \(n\), it follows from \eqref{projection} that
\begin{equation}\label{ApF}
 A_p F(t)=\sum_{\substack{1\leq n\leq N\\p\mid n}}a_ne(n^2t).
\end{equation}
We start by proving the inequality stated in the introduction.

\begin{lemma}\label{propagate}
For every odd prime \(p\) and every \(t\in\T\) we have
\begin{equation}\label{pointwise}
 |F(t)|\leq 2\sqrt p\, A_p|F|(t).
\end{equation}
\end{lemma}
\begin{proof}
The Fourier coefficient of \(F\) at the frequency \(m\) is \(a_n\) if
\(m=n^2\) with \(1\leq n\leq N\), and is zero otherwise. Thus
\eqref{translate} with \(h=F\) reads
$$
 \sum_{n=1}^N\chi_p(n^2)a_ne(n^2t)=\sum_{a=1}^{p-1}c_a F(t+a/p).
$$
If \(p\nmid n\) then \(n^2\) is a nonzero square modulo \(p\), so that
\(\chi_p(n^2)=1\). If \(p\mid n\) then \(\chi_p(n^2)=0\). Thus the left
side is the sum of the terms \(a_ne(n^2t)\) with \(p\nmid n\). By
\eqref{ApF}, the sum of the remaining terms, those with \(p\mid n\), is
\(A_pF(t)\). Adding these two parts of \(F\) we obtain
$$
 F(t)=\sum_{p\mid n}a_ne(n^2t)+\sum_{p\nmid n}a_ne(n^2t)
 = A_pF(t)+\sum_{a=1}^{p-1}c_a F(t+a/p).
$$
We now take absolute values. Since \(A_pF(t)\) is the average of the
numbers \(F(t+a/p)\), we have \(|A_pF(t)|\leq A_p|F|(t)\). Since
\(|c_a|=p^{-1/2}\), the sum over \(a\) is bounded in absolute value by
$$
 \frac1{\sqrt p}\sum_{a=1}^{p-1}|F(t+a/p)|
 \leq\frac1{\sqrt p}\sum_{a=0}^{p-1}|F(t+a/p)|
 =\sqrt p\,A_p|F|(t).
$$
Thus \(|F(t)|\leq(1+\sqrt p)A_p|F|(t)\leq2\sqrt p\,A_p|F|(t)\), which
proves the lemma.
\end{proof}

We now describe the idea of the proof of Theorem~\ref{elemthm}. Suppose
that \(\|F\|_2=1\), so that the mean value \(\int_\T|F|\) is at most
one. Suppose also that \(|F(t)|>\lambda\) at some point \(t\), where
\(\lambda\) is large. Lemma~\ref{propagate} states that
$$
 A_p|F|(t)\geq\frac{|F(t)|}{2\sqrt p}>\frac{\lambda}{2\sqrt p},
$$
and the right side is at least \(4\) when \(p\leq\lambda^2/64\). Thus
for every odd prime \(p\leq\lambda^2/64\), the average of \(|F|\) over
the \(p\) points \(t+a/p\) is at least \(4\), even though the average of
\(|F|\) over all of \(\T\) is at most \(1\). We will show that this can
only happen for \(t\) in a small set.

To see why, consider the function \(A_p|F|-\int_\T|F|\). We have just
seen that it is at least \(3\) at every point where \(|F|>\lambda\), for
each odd prime \(p\leq\lambda^2/64\). On the other hand, as in
\eqref{projection}, this function consists of the terms in the Fourier
expansion of \(|F|\) whose frequencies are nonzero multiples of \(p\).
A nonzero frequency \(m\) is a multiple of few primes, in the sense that
\(\sum_{p\mid m}\log p\leq\log|m|\). Thus if we add the functions
\((\log p)(A_p|F|-\int_\T|F|)\) over the primes \(p\) with
\(\lambda^2/256<p\leq\lambda^2/64\), each term in the Fourier expansion of \(|F|\) occurs with
a coefficient of size at most \(\log|m|\). If the frequencies \(m\) were
bounded by a power of \(N\), Parseval's identity would show that the
\(L^2\) norm of the sum is \(O(\log N)\). However, the sum is at least a
constant multiple of \(\lambda^2\) at every point where \(|F|>\lambda\),
since \(\sum\log p\) over these primes is of order \(\lambda^2\). This
forces the set where \(|F|>\lambda\) to have measure
\(O(\lambda^{-4}(\log N)^2)\). The theorem follows by summing this
estimate over dyadic \(\lambda\). Since the ranges of primes used for
different dyadic \(\lambda\) are disjoint, this can be done without
losing a further logarithm.

There is one difficulty with this outline. Even though the frequencies
of \(F\) are bounded by \(N^2\), the same need not be true of \(|F|\).
For this reason we will work with the majorant of \(|F|\) given by
Lemma~\ref{majorantlemma}, which is a trigonometric polynomial of degree
less than \(2N^2\).

\begin{proof}[Proof of Theorem~\ref{elemthm}]
By homogeneity we may assume \(\sum_{n=1}^N|a_n|^2=1\), so that
\(\|F\|_2=1\) by Parseval's identity. We wish to show that
$$
 \int_\T |F(t)|^4\dt\lesssim(\log N)^2.
$$
We first reduce this to an estimate for the level sets
$$
 E_\lambda=\{t\in\T:|F(t)|>\lambda\}.
$$
On the set where \(|F|\leq32\) we have \(|F|^4\leq32^4\). The rest of
\(\T\) is the union of the sets where \(\lambda<|F|\leq2\lambda\), with
\(\lambda\) ranging over the dyadic numbers \(\lambda\geq32\). Such a
set is contained in \(E_\lambda\), and \(|F|^4\leq16\lambda^4\) on it.
Thus
\begin{equation}\label{dyadic}
 \int_\T|F(t)|^4\dt\leq32^4
 +16\sum_{\substack{\lambda\text{ dyadic}\\\lambda\geq32}}
 \lambda^4|E_\lambda| ,
\end{equation}
and it suffices to show that the sum on the right is \(O((\log N)^2)\).
The restriction to \(\lambda\geq32\) is only for convenience. It will
ensure that all of the primes considered below are odd.

As explained above, we will work with a majorant of \(|F|\). Applying
Lemma~\ref{majorantlemma} with \(D=N^2\), we fix a trigonometric
polynomial \(h\) of degree less than \(2N^2\) with \(h\geq |F|\) and
\(\|h\|_2\leq3\). Note that \(h\) is real-valued and that
\(\int_\T h\leq\|h\|_2\leq3\) by the Cauchy--Schwarz inequality. The
function \(h\) does not depend on \(\lambda\).

Now fix a dyadic \(\lambda\geq32\), and let \(\mathcal P_\lambda\)
denote the set of primes \(p\) with
$$
 \frac{\lambda^2}{256}<p\leq\frac{\lambda^2}{64}.
$$
Since \(\lambda\geq32\), these primes are greater than \(4\), and in
particular they are odd. The upper limit is chosen so that
Lemma~\ref{propagate} gives a useful bound for these primes, as in the
outline above. The lower limit is chosen so that each prime belongs to
\(\mathcal P_\lambda\) for only one dyadic \(\lambda\), which will be
used at the end of the proof. The first step is to show that
\begin{equation}\label{keystep}
 A_ph(t)-\int_\T h>1\qquad\text{for all } t\in E_\lambda
 \text{ and } p\in\mathcal P_\lambda .
\end{equation}
Indeed, since \(h\geq|F|\) pointwise, the average of \(h\) over the
points \(t+a/p\) is at least that of \(|F|\). That is,
\(A_ph(t)\geq A_p|F|(t)\). By Lemma~\ref{propagate} and the definition of
\(E_\lambda\) we have
$$
 A_p|F|(t)\geq\frac{|F(t)|}{2\sqrt p}>\frac{\lambda}{2\sqrt p}.
$$
Finally \(p\leq\lambda^2/64\) gives \(\sqrt p\leq\lambda/8\), so that the
right side is at least \(4\). Thus \(A_ph(t)>4\), and \eqref{keystep}
follows since \(\int_\T h\leq3\).

The second step is to add the inequalities \eqref{keystep} over the
primes in \(\mathcal P_\lambda\), with weights \(\log p\). Let
\begin{equation}\label{Gdef}
 G_\lambda(t)=\sum_{p\in\mathcal P_\lambda}(\log p)
 \left(A_ph(t)-\int_\T h\right).
\end{equation}
This is a real-valued function on \(\T\). By \eqref{keystep} each term
in the sum is at least \(\log p\) when \(t\in E_\lambda\), and so
\eqref{cheb} with \(P=\lambda^2/64\) gives
$$
 G_\lambda(t)\geq\sum_{\lambda^2/256<p\leq\lambda^2/64}\log p
 \gtrsim\lambda^2,\qquad t\in E_\lambda .
$$
In particular \(G_\lambda(t)^2\gtrsim\lambda^4\) for \(t\in E_\lambda\).
Integrating this over \(E_\lambda\) we obtain
\begin{equation}\label{largesum}
 \lambda^4|E_\lambda|\lesssim\int_{E_\lambda}G_\lambda(t)^2\dt
 \leq\int_\T G_\lambda(t)^2\dt .
\end{equation}

The third step is to compute the integral on the right, using the
Fourier expansion of \(h\). By \eqref{projection}, \(A_ph\) consists of
the terms \(\wh h(m)e(mt)\) in the expansion of \(h\) for which
\(p\mid m\). The term with \(m=0\) is the constant
\(\wh h(0)=\int_\T h\), which is removed by the subtraction in
\eqref{Gdef}. Thus
$$
 A_ph(t)-\int_\T h=\sum_{\substack{m\ne0\\p\mid m}}\wh h(m)e(mt).
$$
We insert this into \eqref{Gdef} and collect the terms with a given
frequency. The term \(\wh h(m)e(mt)\) occurs once for each prime
\(p\in\mathcal P_\lambda\) dividing \(m\), with weight \(\log p\). That
is,
$$
 G_\lambda(t)=\sum_{0<|m|<2N^2}\omega_\lambda(m)\wh h(m)e(mt),\qquad
 \omega_\lambda(m)=\sum_{\substack{p\in\mathcal P_\lambda\\p\mid m}}\log p.
$$
Thus \(G_\lambda\) is a trigonometric polynomial whose Fourier
coefficient at \(m\) is \(\omega_\lambda(m)\wh h(m)\), and Parseval's
identity gives
$$
 \int_\T G_\lambda(t)^2\dt=\sum_{0<|m|<2N^2}\omega_\lambda(m)^2|\wh h(m)|^2 .
$$
Combining this with \eqref{largesum} we conclude that
\begin{equation}\label{levelbound}
 \lambda^4 |E_\lambda|\lesssim
 \sum_{0<|m|<2N^2}\omega_\lambda(m)^2|\wh h(m)|^2 .
\end{equation}

It remains to sum \eqref{levelbound} over \(\lambda\). The key point is
that a nonzero integer \(m\) has few prime divisors, in the sense that
\begin{equation}\label{fewprimes}
 \sum_{p\mid m}\log p\leq\log|m| .
\end{equation}
This holds because the product of the distinct primes dividing \(m\)
divides \(m\). Now fix \(m\) with \(0<|m|<2N^2\). A prime \(p\) belongs
to \(\mathcal P_\lambda\) when \(64p\leq\lambda^2<256p\), that is, when
\(8\sqrt p\leq\lambda<16\sqrt p\). Exactly one dyadic number lies in the
interval \([8\sqrt p,16\sqrt p)\). Thus the sets \(\mathcal P_\lambda\)
are disjoint, and each prime dividing \(m\) is counted in
\(\omega_\lambda(m)\) for at most one value of \(\lambda\). By
\eqref{fewprimes},
$$
 \sum_{\substack{\lambda\text{ dyadic}\\\lambda\geq32}}
 \omega_\lambda(m)
 \leq\sum_{p\mid m}\log p\leq\log|m|\lesssim\log N.
$$
Since the \(\omega_\lambda(m)\) are nonnegative, the sum of their
squares is at most the square of their sum, so that
$$
 \sum_{\substack{\lambda\text{ dyadic}\\\lambda\geq32}}
 \omega_\lambda(m)^2\lesssim(\log N)^2 .
$$
Summing \eqref{levelbound} over the dyadic \(\lambda\geq32\) and
using Parseval's identity once more, we obtain
$$
 \sum_{\substack{\lambda\text{ dyadic}\\\lambda\geq32}}
 \lambda^4|E_\lambda|
 \lesssim(\log N)^2\sum_{0<|m|<2N^2}|\wh h(m)|^2
 \leq(\log N)^2\|h\|_2^2\lesssim(\log N)^2 .
$$
In view of \eqref{dyadic} this completes the proof.
\end{proof}

The extra logarithm in this proof occurs in \eqref{levelbound}, where the
sum over prime divisors is squared. We next give a different argument in
which the same sum occurs to the first power.

\section{The reduction to a restriction estimate}\label{reduction}

We now turn to the proof of Theorem~\ref{main}. Write \(L=\log(2N)\). By
duality, the estimate \eqref{sharp} is equivalent to
\begin{equation}\label{dual}
 \sum_{n=1}^N|\wh g(n^2)|^2\lesssim L^{1/2}\|g\|_{4/3}^2.
\end{equation}
Indeed, if \(F(t)=\sum_{n=1}^N a_ne(n^2t)\), then
\begin{equation}\label{pairing}
 \int_\T F(t)\overline{g(t)}\dt
 =\sum_{n=1}^N a_n\overline{\wh g(n^2)}.
\end{equation}
For fixed \(F\), the supremum of the absolute value of this expression
over \(\|g\|_{4/3}=1\) is \(\|F\|_4\). For fixed \(g\), its supremum over
\(\sum_n|a_n|^2=1\) is \((\sum_n|\wh g(n^2)|^2)^{1/2}\). Taking the two
suprema in either order gives the equivalence. We will deduce
\eqref{sharp} from the following estimate.

\begin{proposition}\label{mixed}
Assume GRH. For any finite collection of functions \(g_j\in L^2(\T)\)
indexed by positive integers we have
\begin{equation}\label{mixedineq}
 \sum_{n=1}^N\left|\sum_j\wh g_j(n^2)\right|^2
 \lesssim L\sum_j 2^{-j}\|g_j\|_2^2
          +\left(\sum_j 2^{j/2}\|g_j\|_1\right)^2.
\end{equation}
\end{proposition}

Here and below \(\ind_E\) denotes the characteristic function of \(E\).
Taking \(g_j=\ind_E\) for a single \(j\), the right side of
\eqref{mixedineq} becomes \(L2^{-j}|E|+2^j|E|^2\). Choosing
\(2^j\asymp (L/|E|)^{1/2}\) gives
\(L^{1/2}|E|^{3/2}=L^{1/2}\|\ind_E\|_{4/3}^2\), as required by
\eqref{dual}. Applying this last estimate separately to the level sets of
\(g\) and using the triangle inequality would incur a loss. We will
instead use the fact that the first term in \eqref{mixedineq} is a sum of
squares.

\begin{proof}[Proof of \eqref{sharp} assuming Proposition~\ref{mixed}]
We normalize \(\|F\|_4=1\) and put \(g=|F|^2F\). Then
\(F\overline g=|F|^4\) and \(|g|^{4/3}=|F|^4\), so that
\(\int_\T F\overline g\dt=\|g\|_{4/3}=1\). We wish to write
\(g=\sum_jg_j\) so that the right side of \eqref{mixedineq} is
\(O(L^{1/2})\). On a set where \(|F|\) is of size \(A\), the integrand in
\(L2^{-j}\|g_j\|_2^2\) will be of size \(L2^{-j}A^6\). We would like this
to be \(L^{1/2}A^4\), which suggests taking \(2^j=L^{1/2}A^2\). This
choice also gives \(2^{j/2}A^3=L^{1/4}A^4\) in the second term.

Accordingly, for each \(t\) let \(j(t)\) be the least positive integer
for which
$$
 2^{j(t)}\ge L^{1/2}|F(t)|^2 .
$$
Let \(E_j=\{t:j(t)=j\}\) and put \(g_j=\ind_{E_j}|F|^2F\), so that
\(g=\sum_jg_j\). There are only finitely many nonempty \(E_j\), since
\(F\) is bounded. We have \(\|g_j\|_2^2=\int_{E_j}|F|^6\) and
\(2^{-j(t)}\leq L^{-1/2}|F(t)|^{-2}\). Thus the first term on the right of
\eqref{mixedineq} is
$$
 L\int_\T 2^{-j(t)}|F(t)|^6\dt
 \le L^{1/2}\int_\T |F(t)|^4\dt=L^{1/2}.
$$
By the minimality of \(j(t)\), either \(j(t)=1\) or
\(2^{j(t)-1}<L^{1/2}|F(t)|^2\). In either case
\(2^{j(t)/2}\lesssim 1+L^{1/4}|F(t)|\). Thus
$$
 \sum_j2^{j/2}\|g_j\|_1
 =\int_\T2^{j(t)/2}|F(t)|^3\dt
 \lesssim\int_\T |F|^3\dt+L^{1/4}\int_\T|F|^4\dt
 \lesssim L^{1/4}.
$$
Here \(\int_\T|F|^3\leq1\) by H\"older's inequality, and \(L\geq1\).
Since \(\wh g=\sum_j\wh g_j\), it follows from \eqref{mixedineq} that
\(\sum_{n=1}^N|\wh g(n^2)|^2\lesssim L^{1/2}\). By \eqref{pairing} and
the Cauchy--Schwarz inequality we have
$$
 1=\int_\T F\overline g\dt
 \le\left(\sum_{n=1}^N|a_n|^2\right)^{1/2}
    \left(\sum_{n=1}^N|\wh g(n^2)|^2\right)^{1/2}
 \lesssim L^{1/4}\left(\sum_{n=1}^N|a_n|^2\right)^{1/2},
$$
which is \eqref{sharp}.
\end{proof}

\section{The reduction to quadratic characters}\label{characters}

It suffices to prove Proposition~\ref{mixed} when \(g_j=0\) for every
\(j\) with \(2^j>N\). Indeed, we have \(|\wh g_j(n^2)|\leq\|g_j\|_1\), and
\(\sqrt N<2^{j/2}\) when \(2^j>N\). Thus the triangle inequality in
\(\ell^2\) gives
$$
 \left(\sum_{n=1}^N\left|\sum_{2^j>N}\wh g_j(n^2)\right|^2\right)^{1/2}
 \le \sqrt N\sum_{2^j>N}\|g_j\|_1
 \le \sum_{2^j>N}2^{j/2}\|g_j\|_1 .
$$
It follows that the terms with \(2^j>N\) are controlled by the second
term on the right of \eqref{mixedineq}, and the general case follows from
the inequality \(|x+y|^2\leq2|x|^2+2|y|^2\). In this section and the next
the indices \(i,j\) are positive integers with \(2^i,2^j\le N\).

Let \(\mathcal S\) denote the set of positive squares. We can write the
left side of \eqref{mixedineq} as
$$
 \sum_{m=1}^{N^2}\ind_{\mathcal S}(m)
         \left|\sum_j\wh g_j(m)\right|^2 .
$$
We seek an upper bound for each summand which, on summing over \(m\),
allows us to use Parseval's identity. For this purpose we will majorize
the entire quadratic form in the \(\wh g_j(m)\). This allows us to use a
different range of primes for each pair \(i,j\).

For an odd prime \(p\) let
$$
 \Ip=\big\{(i,j):|\log_2 p-r|\le 1/4
                  \text{ for some } r\in\{i+j,|i-j|\}\big\}.
$$
Here \(\log_2\) denotes the logarithm to base two. Note that \(\Ip\) is
symmetric in \(i\) and \(j\). For fixed \(p\) and \(i\) there are at most
two values of \(j\) for which \((i,j)\in\Ip\). Indeed, the integer \(r\)
in the definition must be the nearest integer to \(\log_2p\). If
\(i+j=r\) then \(j=r-i\), and if \(|i-j|=r\) then \(j=i+r\) or
\(j=i-r\). Since \(j\) is positive, the possibilities \(j=r-i\) and
\(j=i-r\) cannot both occur, so that \(j=i+r\) or \(j=|i-r|\).

For fixed \(i,j\), every prime with \((i,j)\in\Ip\) satisfies
\(\log_2p\leq i+j+1/4\). Thus
\begin{equation}\label{zero}
 \sum_{p:\,(i,j)\in\Ip}\log p
 \le \sum_{p\le 2^{i+j+1}}\log p\lesssim 2^{i+j}
\end{equation}
by \eqref{cheb}.

\begin{lemma}\label{arithmetic}
Assume GRH. For each odd prime \(p\) there are real numbers
\(c_{ij}(p)=c_{ji}(p)\), independent of \(m\), satisfying
\begin{equation}\label{support}
 |c_{ij}(p)|\lesssim 2^{-(i+j)/2}\ind_{\Ip}(i,j)
\end{equation}
such that for every integer \(0<|m|<2N^2\) and every choice of
\(b_j\in\C\),
\begin{align}
 \ind_{\mathcal S}(m)\left|\sum_j b_j\right|^2
 &\le C L\sum_j2^{-j}|b_j|^2 \notag\\
 &\quad+\sum_{p>2}\frac{\log p}{\sqrt p}\,\chi_p(m)
                   \sum_{i,j}c_{ij}(p)b_i\overline{b_j}.
 \label{arithineq}
\end{align}
\end{lemma}

For example, taking only one \(b_j\) nonzero gives a majorant for the
indicator function of the squares consisting of a constant of size
\(O(L2^{-j})\) and a sum of characters over primes \(p\asymp 2^{2j}\).
What we need for general coefficients is the corresponding assertion with
all of the mixed terms present. The two ranges of primes in \(\Ip\) will
arise by taking differences between the points \(\pm i\log 2\) and
\(\pm j\log 2\).

We defer the proof of Lemma~\ref{arithmetic} to Section~\ref{nt}. We
emphasize that \eqref{arithineq} also holds when \(m\) is not a square.
In this case it asserts that the expression on the right is nonnegative.
This will allow us to sum over all frequencies, including those which are
not squares.

The following is the bilinear version of the calculation in
Lemma~\ref{propagate}. Here it will be important to sum the terms
containing \(\chi_p(m)\) in \(m\) before taking absolute values.

\begin{lemma}\label{gauss}
Let \(u,v,h,k\) be trigonometric polynomials with \(|u|\leq h\) and
\(|v|\leq k\). For an odd prime \(p\) we have
\begin{equation}\label{gaussineq}
 \left|\sum_m \chi_p(m)\wh u(m)\overline{\wh v(m)}\right|
 \leq \sqrt p\sum_{\substack{\ell\in\Z\\p\mid\ell}}
       |\wh h(\ell)|\,|\wh k(\ell)|.
\end{equation}
\end{lemma}
\begin{proof}
Using \eqref{translate} with \(u\) in place of \(h\), multiplying by
\(\overline{v(t)}\) and integrating in \(t\), we have
$$
 \sum_m \chi_p(m)\wh u(m)\overline{\wh v(m)}
 =\sum_{a=1}^{p-1}c_a\int_\T u(t+a/p)\overline{v(t)}\dt .
$$
Since \(|c_a|=p^{-1/2}\), \(|u|\leq h\) and \(|v|\leq k\), the absolute
value of the right side is bounded by
$$
 \frac1{\sqrt p}\sum_{a=0}^{p-1}\int_\T h(t+a/p)k(t)\dt
 =\sqrt p\int_\T A_ph(t)k(t)\dt .
$$
Here we have added the nonnegative term corresponding to \(a=0\). By
\eqref{projection} and the fact that \(k\) is real,
$$
 \int_\T A_ph(t)k(t)\dt
 =\sum_{\ell:\,p\mid\ell}\wh h(\ell)\int_\T e(\ell t)k(t)\dt
 =\sum_{\ell:\,p\mid\ell}\wh h(\ell)\overline{\wh k(\ell)} .
$$
Taking absolute values gives \eqref{gaussineq}.
\end{proof}

The point of \eqref{gaussineq} is that the condition \(p\mid\ell\) has
appeared on the right. For instance, if we multiply by
\((\log p)/\sqrt p\) and sum over odd primes \(p\le X\), the coefficient
of \(|\wh h(\ell)|\,|\wh k(\ell)|\) is at most \(\log|\ell|\) for
\(\ell\ne0\), independently of \(X\). For \(\ell=0\) we get a bound of
order \(X\) instead. This accounts for the two terms in
\eqref{mixedineq}.

\begin{proof}[Proof of Proposition~\ref{mixed} assuming Lemma~\ref{arithmetic}]
We again need the frequencies of the majorants to be of size \(O(N^2)\).
With \(D=N^2\) and \(V,W\) as in \eqref{cutoff}, let
$$
 v_j=V*g_j,\qquad h_j=W*|g_j| .
$$
As in the proof of Lemma~\ref{majorantlemma}, both are trigonometric
polynomials of degree less than \(2N^2\), and for \(1\leq n\leq N\) we
have
$$
 \wh v_j(n^2)=\wh V(n^2)\wh g_j(n^2)=\wh g_j(n^2).
$$
Moreover \(|V|\leq W\) and \(\int_\T W=3\) give
\begin{equation}\label{majorant}
 |v_j|\leq h_j,\qquad \|h_j\|_1=3\|g_j\|_1,\qquad
 \|h_j\|_2\leq 3\|g_j\|_2.
\end{equation}
In particular, replacing \(g_j\) by \(v_j\) leaves the left side of
\eqref{mixedineq} unchanged. We can now apply Lemma~\ref{arithmetic}
separately at each of the frequencies of the \(v_j\).

We take \(b_j=\wh v_j(m)\) in \eqref{arithineq} and sum over
\(0<|m|<2N^2\). Only the positive squares contribute to the left side,
and these are the integers \(n^2\) with \(1\leq n<\sqrt2N\). Discarding
the terms with \(n>N\), which are nonnegative, we see that the left side
is
$$
 \sum_{1\leq n<\sqrt{2}N}\left|\sum_j\wh v_j(n^2)\right|^2
 \geq \sum_{n=1}^N\left|\sum_j\wh g_j(n^2)\right|^2 .
$$
The first term on the right contributes at most
$$
 CL\sum_j2^{-j}\sum_m|\wh v_j(m)|^2
 \lesssim L\sum_j2^{-j}\|g_j\|_2^2
$$
by Parseval's identity and \eqref{majorant}, since
\(\|v_j\|_2\leq\|h_j\|_2\). Since the \(c_{ij}(p)\) are independent of
\(m\) and \(\chi_p(0)=0\), the remaining term can be written as
$$
 \sum_{p>2}\frac{\log p}{\sqrt p}\sum_{i,j}c_{ij}(p)
 \sum_m\chi_p(m)\wh v_i(m)\overline{\wh v_j(m)} .
$$
We apply Lemma~\ref{gauss} to the inner sum, with \(u=v_i\), \(v=v_j\),
\(h=h_i\) and \(k=h_j\), and use \eqref{support}. The factor \(\sqrt p\)
in \eqref{gaussineq} cancels the denominator. Since the \(h_j\) have
degree less than \(2N^2\), only the frequencies \(|\ell|<2N^2\) occur.
Reversing the order of summation in \(p\) and \(\ell\), we see that the
remaining term is at most a constant multiple of
\begin{equation}\label{primesum}
 \sum_{|\ell|<2N^2}\ \sum_{\substack{p>2\\p\mid\ell}}
   \log p\sum_{(i,j)\in\Ip}
   2^{-(i+j)/2}|\wh h_i(\ell)|\,|\wh h_j(\ell)|.
\end{equation}
Note that \(\ell\) is now a frequency of the \(h_j\). Even though the
term at \(m=0\) vanished, we must still estimate the term at \(\ell=0\).

Consider first \(\ell=0\). Here the condition \(p\mid\ell\) holds for
every prime \(p\), so that the sum over \(p\) is unrestricted. Since
\(h_i\) is nonnegative we have
\(\wh h_i(0)=\|h_i\|_1=3\|g_i\|_1\). Summing first over \(p\) and using
\eqref{zero}, we get a contribution
$$
 \lesssim\sum_{i,j}2^{-(i+j)/2}\|h_i\|_1\|h_j\|_1\,2^{i+j}
 \lesssim\left(\sum_i 2^{i/2}\|g_i\|_1\right)^2 .
$$

For \(\ell\ne0\) we sum first over \(i,j\). Fix \(p\) and let
\(x_i=2^{-i/2}|\wh h_i(\ell)|\). By the inequality
\(x_ix_j\leq(x_i^2+x_j^2)/2\) and the symmetry of \(\Ip\) we have
$$
 \sum_{(i,j)\in\Ip}x_i x_j
 \le\frac12\sum_{(i,j)\in\Ip}(x_i^2+x_j^2)
 =\sum_{(i,j)\in\Ip}x_i^2
 \le 2\sum_i x_i^2,
$$
since each \(i\) occurs with at most two values of \(j\). This bound does
not depend on \(p\). We may therefore sum over the primes dividing
\(\ell\) using \eqref{fewprimes}, which gives
\(\sum_{p\mid\ell}\log p\le\log|\ell|\lesssim L\). Thus the contribution
from the nonzero frequencies in
\eqref{primesum} is
$$
 \lesssim L\sum_i 2^{-i}\sum_\ell|\wh h_i(\ell)|^2
 \lesssim L\sum_i2^{-i}\|g_i\|_2^2
$$
by Parseval's identity and \eqref{majorant}. Combining the two estimates
proves \eqref{mixedineq}.
\end{proof}

Comparing \eqref{primesum} with \eqref{levelbound}, we see that the sum
over prime divisors now occurs only once. The fact that there are at most
two choices of \(j\) for each \(p\) and \(i\) allows us to retain this
saving when we sum over the level sets.

\section{Proof of Lemma~\ref{arithmetic}}\label{nt}

Up to this point we have fixed \(p\) and viewed the Legendre symbol
\(\chi_p(m)\) as a function of \(m\). We now fix \(m\) and consider it as
a function of \(p\).

Let \(m\) be a nonzero integer and write \(m=d r^2\), where \(d\) is a
squarefree integer, possibly negative, and \(r\) is positive. Put
\(\Delta=d\) if \(d\equiv1\pmod4\) and \(\Delta=4d\) otherwise. The
Kronecker symbol \(\chi=(\Delta/\cdot)\) is a primitive real Dirichlet
character of conductor \(q=|\Delta|\). Note that \(q\leq4|m|\). For odd
primes \(p\nmid m\) we have
$$
 \chi(p)=\leg{\Delta}{p}=\leg{d}{p}=\leg{m}{p}=\chi_p(m)
$$
since \(4\) and \(r^2\) are nonzero squares modulo \(p\). Moreover
\(q=1\) if and only if \(d=1\), that is, if and only if \(m\) is a
positive square. In this case \(L(s,\chi)=\zeta(s)\). We will use GRH
only for the \(L\)-functions of these characters.

Thus the pole of \(\zeta(s)\) distinguishes the squares from the other
integers. The purpose of the oddness assumption in the next lemma is to
make the pole term and the sum over zeros have the same sign. In what
follows a sum over \(p,a\) is taken over all primes \(p\) and all
integers \(a\geq1\).

\begin{lemma}\label{explicit}
Let \(\chi\) be a real primitive Dirichlet character of conductor \(q\),
including \(q=1\). Assume that the nontrivial zeros of \(L(s,\chi)\) lie
on \(\Re s=1/2\). For odd \(f\in C_c^\infty(\R,\C)\) put
$$
 B_f(y)=\int_\R f(x+y)\overline{f(x)}\dx,\qquad
 A_f(s)=\int_\R f(x)e^{(s-1/2)x}\dx .
$$
Then
\begin{equation}\label{weilbound}
 \ind_{\{q=1\}}|A_f(1)|^2
 \le C\big(\log(2q)\|f\|_2^2+\|f'\|_2^2\big)
       -\sum_{p,a}\frac{\log p}{p^{a/2}}\,\chi(p^a) B_f(a\log p).
\end{equation}
\end{lemma}
\begin{proof}
The correlation \(B_f\) is real and even. Indeed, the substitution
\(x\mapsto x+y\) gives \(B_f(-y)=\overline{B_f(y)}\), and the substitution
\(x\mapsto -x\) gives \(B_f(-y)=B_f(y)\), since \(f\) is odd. Let
$$
 H(s)=\int_\R B_f(y)e^{(s-1/2)y}\,dy
     =A_f(s)\overline{A_f(1-\bar s)} .
$$
The second equality follows by making the change of variables \(z=x+y\)
in the double integral, which then separates into the product of the
integrals of \(f(z)e^{(s-1/2)z}\) and \(\overline{f(x)}e^{-(s-1/2)x}\).
The first of these is \(A_f(s)\), and the second is the complex conjugate
of \(A_f(1-\bar s)\). Since \(B_f\) is even we have \(H(s)=H(1-s)\).
Moreover
\begin{equation}\label{signs}
 H(1/2+iu)=|A_f(1/2+iu)|^2,\qquad
 H(0)=H(1)=-|A_f(1)|^2 .
\end{equation}
Indeed, if \(s=1/2+iu\) then \(1-\bar s=s\), which gives the first
identity. For the second, the substitution \(x\mapsto-x\) gives
\(A_f(0)=-A_f(1)\), since \(f\) is odd, so that
\(H(1)=A_f(1)\overline{A_f(0)}=-|A_f(1)|^2\).

Write \(\chi(-1)=(-1)^\kappa\) with \(\kappa\in\{0,1\}\). The
Guinand--Weil explicit formula in this normalization reads
\begin{align}
 \sum_\rho H(\rho)-\ind_{\{q=1\}}\big(H(0)+H(1)\big)
 &=\log(q/\pi)B_f(0)+G_\kappa(f) \notag\\
 &\quad-2\sum_{p,a}\frac{\log p}{p^{a/2}}\,\chi(p^a)B_f(a\log p),
 \label{weil}
\end{align}
where the nontrivial zeros \(\rho\) of \(L(s,\chi)\) are counted with
multiplicity and
$$
 G_\kappa(f)=\frac1{2\pi}\int_\R H(1/2+iu)\,
  \Re\frac{\Gamma'}{\Gamma}\left(\frac{1/2+\kappa+iu}{2}\right)du .
$$
For the nonprincipal case see~\cite[eq.~(2.1)]{GW}. Since the sign of the
pole term is important for us, we indicate how \eqref{weil} is obtained
in the present normalization. Consider the completed function
$$
 \mathcal L(s,\chi)=(q/\pi)^{(s+\kappa)/2}
       \Gamma\left(\frac{s+\kappa}{2}\right)L(s,\chi).
$$
Since \(\chi\) is real, the functional equation has the form
\(\mathcal L(s,\chi)=\varepsilon_\chi\mathcal L(1-s,\chi)\) for a
constant \(\varepsilon_\chi\) of modulus one. Taking the logarithmic
derivative gives
$$
 \frac{\mathcal L'}{\mathcal L}(s,\chi)
 =-\frac{\mathcal L'}{\mathcal L}(1-s,\chi).
$$
Together with \(H(s)=H(1-s)\) this gives
\begin{equation}\label{contour}
 \sum_\rho H(\rho)-\ind_{\{q=1\}}\big(H(0)+H(1)\big)
 =\frac{2}{2\pi i}\int_{\Re s=2}
          H(s)\frac{\mathcal L'}{\mathcal L}(s,\chi)\,ds .
\end{equation}
Indeed, one shifts the line of integration to \(\Re s=-1\). The integral
on the new line is the negative of the original integral by the
substitution \(s\mapsto1-s\). Thus the difference of the two integrals,
which is twice the original integral, is \(2\pi i\) times the sum of the
residues of the integrand in the strip \(-1<\Re s<2\). Each zero
contributes its multiplicity as a residue of the logarithmic derivative.
In the case \(q=1\) the completed function has simple poles at \(s=0\)
and \(s=1\), each of which contributes \(-1\). There are no other poles,
since the trivial zeros of \(L(s,\chi)\) are cancelled by the poles of
the gamma factor.

To justify the shift, for fixed \(q\) one may take the horizontal sides
at heights \(\pm T\) tending to infinity with
\(|\gamma-T|\gtrsim_q 1/\log T\) for every zero ordinate \(\gamma\). Such
heights exist since a unit interval contains \(O_q(\log T)\) ordinates.
The standard partial fraction expansion then bounds the logarithmic
derivative on these segments by \(O_q(\log^2 T)\). Since \(H\) decays
faster than any power of \(T\) in this strip, the horizontal integrals
tend to zero.

We now evaluate the right side of \eqref{contour}. We have
$$
 \frac{\mathcal L'}{\mathcal L}(s,\chi)
 =\frac12\log\frac q\pi
  +\frac12\,\frac{\Gamma'}{\Gamma}\left(\frac{s+\kappa}{2}\right)
  +\frac{L'}{L}(s,\chi),
$$
and we consider the contributions of the three terms in turn. We will
use
$$
 \frac{L'}{L}(s,\chi)=-\sum_{p,a}\frac{(\log p)\chi(p^a)}{p^{as}},
 \qquad \frac1{2\pi i}\int_{\Re s=2}H(s)k^{-s}\,ds
       =k^{-1/2}B_f(\log k).
$$
The second identity holds for every \(k\geq1\). Indeed, \(H(2+iu)\) is
the integral of \(B_f(y)e^{3y/2}e^{iuy}\) in \(y\), so that Fourier
inversion at \(y=\log k\) gives \(k^{-2}k^{3/2} B_f(\log k)\). Taking
\(k=1\), the constant term contributes \(\log(q/\pi)B_f(0)\). Taking
\(k=p^a\) and summing, the Dirichlet series contributes the sum over
\(p,a\) in \eqref{weil}. Finally, the integral containing
\(\Gamma'/\Gamma\) can be shifted to \(\Re s=1/2\), since this function
has no poles in \(\Re s>0\). Since \(H(1/2+iu)\) is real and even in
\(u\), pairing \(u\) with \(-u\) leaves only the real part of
\(\Gamma'/\Gamma\). This gives \(G_\kappa(f)\) and proves \eqref{weil}.

By Stirling's formula the real part of the logarithmic derivative of
\(\Gamma\) in \(G_\kappa(f)\) is \(O(\log(2+|u|))\), which is
\(O(1+u^2)\). Now \(A_f(1/2+iu)\) is the integral of \(f(x)e^{iux}\),
that is, a Fourier transform of \(f\), and \(-iuA_f(1/2+iu)\) is the
corresponding transform of \(f'\). Consequently Plancherel's theorem
gives
$$
 |G_\kappa(f)|\lesssim
 \int_\R (1+u^2)|A_f(1/2+iu)|^2\,du
 \lesssim \|f\|_2^2+\|f'\|_2^2 .
$$
By hypothesis every nontrivial zero has the form \(\rho=1/2+i\gamma\)
with \(\gamma\) real. Thus by \eqref{signs} the left side of \eqref{weil}
is
$$
 \sum_{\rho=1/2+i\gamma}|A_f(1/2+i\gamma)|^2
       +2\,\ind_{\{q=1\}}|A_f(1)|^2 .
$$
We discard the first term, which is nonnegative. Using
\(B_f(0)=\|f\|_2^2\) and \(\log(q/\pi)\leq\log(2q)\), and dividing by
two, we obtain \eqref{weilbound}.
\end{proof}

We now return to Lemma~\ref{arithmetic}. We have some freedom in the
choice of \(f\). We require \(A_f(1)=\sum_j b_j\), while the squared
\(L^2\) norm of \(f\) should be bounded by a constant times
\(\sum_j2^{-j}|b_j|^2\). A translate of a fixed function by \(j\log 2\)
multiplies its integral against \(e^{x/2}\) by \(2^{j/2}\). This suggests
taking a sum of such translates with coefficients of size
\(2^{-j/2}|b_j|\) and then extending oddly.

\begin{proof}[Proof of Lemma~\ref{arithmetic}]
Fix an even, nonnegative \(\phi\in C_c^\infty(\R)\) supported on
\([-(\log 2)/8,(\log 2)/8]\) with \(\int_\R\phi(x)e^{x/2}\dx=1\). Put
\begin{equation}\label{functions}
 \phi_j(x)=\frac{\phi(x-j\log 2)-\phi(x+j\log 2)}
                    {2^{j/2}-2^{-j/2}},\qquad f(x)=\sum_j b_j \phi_j(x).
\end{equation}
By a change of variables, the two translates in the numerator have
integrals \(2^{j/2}\) and \(2^{-j/2}\) against \(e^{x/2}\). Thus
\(A_{\phi_j}(1)=1\) and \(A_f(1)=\sum_j b_j\). Each \(\phi_j\) is odd,
since \(\phi\) is even, and so \(f\) is odd. As \(j\ge1\), the
denominator in \eqref{functions} is at least \(2^{j/2}/2\), so that
\(\|\phi_j\|_2^2+\|\phi_j'\|_2^2\lesssim2^{-j}\). The translates in
\eqref{functions} have pairwise disjoint supports, since their centers
\(\pm j\log2\) are separated by at least \(\log2\). Thus
\begin{equation}\label{norms}
 \|f\|_2^2+\|f'\|_2^2
 =\sum_j |b_j|^2\big(\|\phi_j\|_2^2+\|\phi_j'\|_2^2\big)
 \lesssim \sum_j2^{-j}|b_j|^2 .
\end{equation}

We take the character attached to \(m\) at the start of this section and
apply Lemma~\ref{explicit}, as we may by GRH. The left side of
\eqref{weilbound} is \(\ind_{\mathcal S}(m)|\sum_jb_j|^2\), since \(q=1\)
exactly when \(m\) is a positive square. Since \(q\le4|m|<8N^2\) we have
\(\log(2q)\lesssim L\). Thus by \eqref{norms} the norm terms in
\eqref{weilbound} are bounded by the first term of \eqref{arithineq}. We
claim that with another error of this size we may replace the sum in
\eqref{weilbound} by its terms with \(a=1\) and \(p\) odd, and replace
\(\chi(p)\) by \(\chi_p(m)\) there.

Indeed, \(|B_f(y)|\le\|f\|_2^2\) by the Cauchy--Schwarz inequality. Also
\(2^j\le N\), so that \(f\) is supported on \([-L,L]\), because
\(j\log2+(\log2)/8\leq\log N+\log2=L\). It follows that \(B_f(y)\)
vanishes for \(|y|>2L\). In particular a term with \(a=2\) contributes
only if \(2\log p\leq2L\), that is, \(p\leq2N\). The terms with
\(a\ge2\) therefore contribute in absolute value at most
$$
 \|f\|_2^2\left(\sum_{p\le 2N}\frac{\log p}{p}
        +\sum_p\sum_{a\ge3}\frac{\log p}{p^{a/2}}\right)
 \lesssim L\|f\|_2^2 .
$$
Here the first sum is \(O(L)\) by applying \eqref{cheb} on dyadic
intervals, and the second is bounded by a constant times
\(\sum_{n\ge2}(\log n)n^{-3/2}\). Next recall that \(\chi(p)=\chi_p(m)\)
for the odd primes not dividing \(m\), while for the odd primes dividing
\(m\) we have \(\chi_p(m)=0\) and \(|\chi(p)|\leq1\). Thus the term with
\(p=2\) and the change of character at the odd primes dividing \(m\) cost
at most
$$
 C\|f\|_2^2\left(1+\sum_{p\mid m}\log p\right)
 \lesssim L\|f\|_2^2 .
$$
This proves the claim by \eqref{norms}.

After these replacements, \eqref{weilbound} becomes
$$
 \ind_{\mathcal S}(m)\left|\sum_j b_j\right|^2
 \le CL\sum_j 2^{-j}|b_j|^2
       -\sum_{p>2}\frac{\log p}{\sqrt p}\,\chi_p(m) B_f(\log p).
$$
It remains to expand \(-B_f(\log p)\) using \(f=\sum_jb_j\phi_j\). The
coefficient of \(b_i\overline{b_j}\) is
$$
 c_{ij}(p)=-\int_\R \phi_i(x+\log p)\phi_j(x)\dx.
$$
It is real, since the \(\phi_j\) are real. It is symmetric by the
substitution \(x\mapsto-x-\log p\), since the \(\phi_j\) are odd. It has
size \(O(2^{-(i+j)/2})\) by the Cauchy--Schwarz inequality and the bound
\(\|\phi_j\|_2\lesssim2^{-j/2}\). If the integrand is nonzero, then \(x\)
and \(x+\log p\) lie within \((\log 2)/8\) of \(\pm j\log 2\) and
\(\pm i\log 2\), respectively. Subtracting, we see that \(\log p\) lies
within \((\log2)/4\) of one of the four numbers
\(\pm i\log2\pm j\log2\). Since \(\log p\geq\log3\), this number must be
positive, and it is therefore \((i+j)\log2\) or \(|i-j|\log2\). This is
precisely the support condition in \eqref{support}. This proves
\eqref{arithineq}, and completes the proof of Theorem~\ref{main}.
\end{proof}

\section{Sharpness and further remarks}\label{sharpness}

We now give a proof of the lower bound
\(K_4(N)\gtrsim(\log N)^{1/4}\) stated in the introduction. By
orthogonality,
$$
 \int_\T\left|\sum_{n=1}^Ne(n^2t)\right|^4\dt
 =\#\{(x,y,z,w)\in\{1,\ldots,N\}^4:x^2+y^2=z^2+w^2\}.
$$
Let \(R\) be a sufficiently large dyadic number with \(R\le N/32\). Choose
relatively prime integers \(u,v\) satisfying
$$
 R\le u<2R,\qquad R/8\le v<R/4,
$$
and choose integers \(k,l\) independently in \([N/(8R),N/(4R)]\). Set
$$
 x=ku-lv,\qquad y=kv+lu,\qquad z=ku+lv,\qquad w=lu-kv .
$$
We have \(ku\geq N/8\) and \(lv<N/16\), so that \(x>0\), and similarly
\(w>0\). Also \(ku<N/2\) and \(lv<N/16\), so that \(z<N\), and similarly
\(y<N\). Thus all four integers lie between \(1\) and \(N\). A direct
computation gives \(x^2+y^2=z^2+w^2=(k^2+l^2)(u^2+v^2)\). Moreover,
$$
 \frac{x+z}{y-w}=\frac{u}{v}.
$$
Since \(u\) and \(v\) are relatively prime, reducing the fraction
recovers \(u,v\) and hence \(R\). The identities \(x+z=2ku\) and
\(y+w=2lu\) then recover \(k,l\). Thus the solutions obtained from
distinct choices of the parameters are distinct.

To see that there are \(\gtrsim R^2\) choices of \(u,v\), note that there
are \(R^2/8\) pairs before imposing the coprimality condition. If \(u,v\)
have a common divisor \(d>1\), there are at most \(R/d+1\) choices for
\(u\) and \(R/(8d)+1\) choices for \(v\) for this \(d\). Thus the number
of pairs we discard is at most
$$
 \sum_{2\leq d\leq R/4}\left(\frac{R}{d}+1\right)
               \left(\frac{R}{8d}+1\right)
 \leq \frac{R^2}{8}\sum_{d=2}^\infty\frac1{d^2}+O(R\log R).
$$
The sum over \(d\) is at most \(1/4+\int_2^\infty x^{-2}\dx=3/4\). There
are \(\gtrsim (N/R)^2\) choices of \(k,l\), so that each \(R\)
contributes \(\gtrsim N^2\) solutions. Since there are \(\gtrsim\log N\)
admissible values of \(R\) when \(N\) is large, the fourth moment is
\(\gtrsim N^2\log N\). This gives the lower bound
\(K_4(N)\gtrsim(\log N)^{1/4}\). The reverse estimate for this particular
choice of coefficients is classical, see~\cite[Section 2]{CG}.

We end with two remarks. First, even the sharp form of the estimate at
\(p=4\) leaves a gap in Rudin's problem. Indeed, writing
\(1/p=(1-\theta)/2+\theta/4\), H\"older's inequality gives
\(\|F\|_p\leq\|F\|_2^{1-\theta}\|F\|_4^\theta\). Since
\(\theta=2-4/p\), Parseval's identity and Theorem~\ref{elemthm} give
$$
 K_p(N)\leq K_4(N)^\theta\lesssim (\log(2N))^{1-2/p},
 \qquad 2<p<4 ,
$$
and assuming GRH the exponent improves to \(1/2-1/p\) by \eqref{sharp}.
In either case the bound still grows with \(N\) for every fixed \(p>2\).

Second, the estimates in Theorem~\ref{elemthm} and Theorem~\ref{main}
depend on \(N\), that is, on the diameter of the set of squares under
consideration. It would be interesting to develop a ``diameter free''
estimate, in which the constant depends only on the number of squares.
For instance, let \(A\) be an arbitrary set of \(k\) squares. If the
elements of \(A\) are at most \(N^2\), then taking \(a_n=\ind_A(n^2)\) in
Theorem~\ref{elemthm} shows that the number of solutions to \(x+y=z+w\)
with \(x,y,z,w\in A\) is \(O(k^2(\log N)^2)\). A conjecture of Chang,
see~\cite[Conjecture 4]{CG}, asserts that this number is
\(O_\epsilon(k^{2+\epsilon})\) with no restriction on the size of the
elements of \(A\). We refer the reader to~\cite{C} and~\cite{S} for
results in this direction.

\section*{Statement on AI usage}

This paper was developed in discussions between the author and OpenAI's
ChatGPT.

\end{document}